\documentclass[11pt,a4paper,reqno]{amsart}
\ifdefined\pdfmapfile\pdfmapfile{=lm.map}\pdfmapfile{+symbols.map}\pdfmapfile{+cm.map}\fi
\usepackage[T1]{fontenc}
\usepackage{lmodern}
\usepackage{amssymb,amsmath,amsthm,mathtools,mathrsfs, comment}
\usepackage[
    a4paper,
    top=1in,
    bottom=1in,
    left=1in,
    right=1in,
    includefoot
]{geometry}
\usepackage[hidelinks]{hyperref}
\usepackage[dvipsnames]{xcolor}

\usepackage[
    backend=biber,
    style=numeric-comp,
    sorting=nyt,
    sortcites=true
]{biblatex}

\usepackage{microtype}
\usepackage[backend=biber]{biblatex}
\numberwithin{equation}{section}
\theoremstyle{plain}
\newtheorem{theorem}{Theorem}[section]
\newtheorem{lemma}[theorem]{Lemma}
\newtheorem{proposition}[theorem]{Proposition}
\newtheorem{corollary}[theorem]{Corollary}

\theoremstyle{remark}

\newcommand{\R}{\mathbb R}
\newcommand{\Sp}{\mathcal S_p}
\newcommand{\F}{\mathcal F}
\newcommand{\BB}{\mathcal B}
\newcommand{\cW}{\mathcal W}
\newcommand{\cN}{\mathcal N}
\newcommand{\one}{\mathbf 1}
\newcommand{\eps}{\varepsilon}
\newcommand{\dist}{\operatorname{dist}}

\newcommand{\supp}{\operatorname{supp}}

\DeclareMathOperator{\tr}{tr}

\ifdefined\pdfmapfile\pdfmapfile{+euler.map}\pdfmapfile{+rsfs.map}\fi
\newcommand{\Bound}{\mathfrak B}

\title[Plunge bounds on two domains]{Plunge Bounds for Fourier Concentration on Minkowski regular Domains}
\author{Reza Azimifard}
\address{Harmonic Research \& Technologies, LLC (HRT), New York City, USA}
\email{afard@harmonicrt.com}
\author{Kevin Hughes}
\address{Independent Researcher, Edinburgh, UK}
\email{khughes.math@gmail.com}
\author{Arie Israel}
\address{Department of Mathematics, The University of Texas at Austin, Austin, TX, USA}
\email{arie@math.utexas.edu}
\author{Azita Mayeli}
\address{Department of Mathematics, CUNY Graduate Center, New York, NY, USA}
\email{amayeli@gc.cuny.edu}

\date{}
\thanks{A.~Israel was supported in part by National Science Foundation grant DMS-2453770.
A.~Mayeli was supported in part by National Science Foundation grant DMS-2453769 and PSC--CUNY grant 67807-00~57.}

\begin{document}

\begin{abstract}
We establish quantitative bounds on the plunge count for the spatio-spectral limiting operator
\[
 T_{E,F}=P_E\F^{-1}P_F\F P_E,
\]
where $E,F\subset\R^d$ are bounded measurable sets, $d\ge2$, $\F$ is the unitary Fourier transform, and $P_E$ denotes multiplication by the indicator function of $E$.
Suppose that $\partial E$ and $\partial F$ have finite upper Minkowski content of dimensions $d-\alpha_E$ and $d-\alpha_F$, respectively, where $0<\alpha_E,\alpha_F\le1$.

For $c\ge1$ and $0<\eps<1/2$, let $M_\eps(cE,F)$ denote the number of eigenvalues of $T_{cE,F}$ in $(\eps,1-\eps)$.
Set $\alpha_*=\min\{\alpha_E,\alpha_F\}$ and $\tau=\log(1/\eps)$.
For any fixed $\beta\ge1$, we prove that
\[
 M_\eps(cE,F)\le C_{E,F,\beta}\,c^{d-\alpha_*}\tau^{\alpha_*}
 \begin{cases}
  1+\log_+(c/\tau), & \alpha_E=\alpha_F,\\
  1, & \alpha_E\ne\alpha_F,
 \end{cases}
\]
uniformly for $\tau\le\beta c$.
In particular, the estimate allows $\eps$ to decrease exponentially in $c$.

When $\alpha_E=\alpha_F=1$, our estimate improves the general bound of Kulikov and Dam Larsen~\cite{Kulikov-Larsen} by removing one logarithmic factor.
For fixed $\eps$, this yields the optimal growth rate $c^{d-1}\log c$ over this class of domains.

We also establish stability estimates under measurable perturbations of the spatial and frequency domains, without imposing boundary regularity on the perturbed sets. 
The perturbation terms are controlled by cubical covering numbers of the corresponding symmetric differences.
\end{abstract}

\maketitle

\section{Introduction}

For bounded measurable sets $E,F\subset\R^d$, let $P_E$ denote multiplication by $\one_E$, and use the unitary Fourier transform
\begin{equation}\label{eq:fourier}
 (\F f)(\xi)=(2\pi)^{-d/2}\int_{\R^d}e^{-ix\cdot\xi}f(x)\,dx.
\end{equation}
Put $\BB_F=\F^{-1}P_F\F$ and
\begin{equation}\label{eq:operators}
 T_{E,F}=P_E\BB_FP_E.
\end{equation}
The operator $T_{E,F}$ is a positive trace-class contraction satisfying
\begin{equation}\label{eq:trace}
 \tr(T_{E,F})=(2\pi)^{-d}|E||F|.
\end{equation}
Write the eigenvalues of $T_{E,F}$, counted with multiplicity, as $\lambda_j(E,F)\in[0,1]$ ($j \geq 1$).
For $c\ge1$, write $cE=\{cx:x\in E\}$.

The study of $T_{E,F}$ originates in the classical work of Slepian, Landau and Pollak on time- and band-limited functions~\cite{Bell1,Bell2,Bell3}.
For a nonzero function $f$ supported in $E$, the Rayleigh quotient $\langle T_{E,F}f,f\rangle/\|f\|_2^2$ measures the proportion of its Fourier energy concentrated in $F$.
A remarkable feature of $T_{cE,F}$ is the clustering of its eigenvalues near zero and one as $c\to\infty$.
Apart from the transition modes, $T_{E,F}$ acts approximately as the orthogonal projection onto the subspace spanned by its eigenfunctions with eigenvalues exceeding a fixed threshold $\delta\in(0,1)$.
Let $N_\delta(E,F)$ denote the dimension of this subspace.
For each fixed $\delta\in(0,1)$, Landau's eigenvalue distribution theorem~\cite{Landau75} gives
\[
 N_\delta(cE,F)=(2\pi)^{-d}c^d|E||F|+o(c^d),
 \qquad c\to\infty.
\]
As $\delta$ increases through $(\eps,1-\eps)$, the total drop in the effective dimension $N_\delta(E,F)$ is the \emph{plunge count}
\begin{equation}\label{eq:count}
 M_\eps(E,F)=\#\{j:\eps<\lambda_j(E,F)<1-\eps\},
 \qquad 0<\eps<\tfrac12.
\end{equation}

For $d\ge2$, we establish quantitative upper bounds on $M_\eps(E,F)$ in terms of $\eps$, the sizes of $E$ and $F$, and the volumes of neighborhoods of their boundaries.
When both boundaries have finite upper Minkowski content of codimension one, our estimate removes one logarithmic factor from the general bound of Kulikov and Dam Larsen~\cite{Kulikov-Larsen}.
More generally, we allow fractional boundary codimensions, which may differ for $E$ and $F$.
We also establish stability estimates under simultaneous perturbations of the spatial and frequency sets.

One motivation for studying the plunge count is to bound the error in Landau's one-term formula for $N_\delta(cE,F)$.
For fixed $\delta\in(0,1)$, Landau and Widom~\cite{LandauWidom80} obtained a two-term asymptotic formula for $N_\delta(cE,F)$ when $E$ and $F$ are finite unions of bounded intervals in $\R$.
In higher dimensions, analogous results follow from the work of Sobolev~\cite{Sobolev2015} for piecewise smooth domains and, more recently, of Fournais, Dam Larsen, Seiringer and Solovej~\cite{FLSS2026} for sets of finite perimeter.
These two-term formulas describe the asymptotic behavior of $N_\delta(cE,F)$ for fixed $\delta$.
Our results are complementary, providing quantitative bounds on the remainder in Landau's one-term formula, with explicit dependence on the geometry of the domains and on $\delta$.
Our estimates apply to sets with fractal boundaries and allow $\delta$ to decrease exponentially in $c$.
It would be interesting to determine under what geometric hypotheses a second term exists when one or both sets have infinite perimeter.

\subsection{Main estimate}\label{sec:mink}
We obtain our bounds on the plunge count from Schatten estimates for the operator
\[
 A_{E,F}=P_{E^c}\BB_FP_E.
\]
Since $A_{E,F}^*A_{E,F}=T_{E,F}-T_{E,F}^2$, the plunge count $M_\eps(E,F)$ is precisely the number of singular values of $A_{E,F}$ exceeding $\sqrt{\eps(1-\eps)}$.

For a compact operator $A$, let $s_j(A)$ denote its singular values.
For $p>0$, the Schatten class $\Sp$ consists of those operators for which
\[
 \|A\|_{\Sp}^p=\sum_{j\ge1}s_j(A)^p<\infty.
\]
For $0<p<1$, $\|\cdot\|_{\Sp}$ is a quasi-norm.

Throughout, we use the norm $|z|=\max_{1\le j\le d}|z_j|$ on $\R^d$.
All distances and neighborhoods are defined with respect to the induced metric.
For a set $H\subset\R^d$ and $t>0$, write $H_t=\{x:\dist(x,H)<t\}$.
By convention, $H_0=H$.
For $0<\alpha\le1$ we say that a bounded measurable set $G$ has \emph{upper Minkowski boundary codimension at least $\alpha$} if $0<|G|<\infty$ and
\begin{equation}\label{eq:alpha}
 \limsup_{t\to 0}t^{-\alpha}|(\partial G)_t|<\infty.
\end{equation}
For such $G$, we fix an exponent $\alpha$ satisfying~\eqref{eq:alpha} and denote it by $\alpha_G$.
We call $G$ \emph{Minkowski-admissible} if~\eqref{eq:alpha} holds with $\alpha=1$.
Property~\eqref{eq:alpha} implies $|\partial G|=0$.
Consequently, $G$ agrees with its topological interior up to a null set.

For the quantitative statements below, fix an axis-parallel cube of sidelength $\mathcal{L}_G>0$ containing $G$, and a constant $\mathcal{P}_G>0$ such that
\begin{equation}\label{eq:quantitative}
 |(\partial G)_t|\le \mathcal{P}_Gt^{\alpha_G},\qquad 0<t\le \mathcal{L}_G.
\end{equation}
Such a constant exists by~\eqref{eq:alpha} and boundedness.
For sets $E,F$ with data $(\mathcal{L}_E,\mathcal{P}_E,\alpha_E)$ and $(\mathcal{L}_F,\mathcal{P}_F,\alpha_F)$ as in~\eqref{eq:quantitative}, put
\[
 \vec\alpha=(\alpha_E,\alpha_F),\quad \alpha_*=\min\{\alpha_E,\alpha_F\}
\]
and define, for a spectral parameter $\tau>0$,
\begin{equation}\label{eq:geometric-bound}
\begin{aligned}
 \Bound_{E,F}(\tau)={}&\mathcal{P}_E\mathcal{P}_F \mathcal{L}_E^{\alpha_E-\alpha_*}\mathcal{L}_F^{\alpha_F-\alpha_*}\tau^{\alpha_*}
 \begin{cases}
 1+\log_+ \left(\dfrac{\mathcal{L}_E\mathcal{L}_F}{\tau} \right)
 &\alpha_E=\alpha_F,\\[2pt]
 1
 &\alpha_E\ne\alpha_F.
 \end{cases}
\end{aligned}
\end{equation}
Here, we write $\log=\log_2$ and $\log_+(t)=\max\{\log t,0\}$.

\begin{theorem}[Schatten and plunge-count bounds]\label{thm:fractional}
Let $d\ge2$, and let $E,F\subset\R^d$ be bounded measurable sets of positive measure with prescribed data $(\mathcal{L}_E,\mathcal{P}_E,\alpha_E)$ and $(\mathcal{L}_F,\mathcal{P}_F,\alpha_F)$.
Fix $\beta\ge1$.
Then there exists a constant $C_{d,\vec\alpha,\beta}$ such that for every $\frac{1}{\beta\mathcal{L}_E\mathcal{L}_F}\le p\le1$, we have
\begin{equation}\label{eq:mainSp}
 \|A_{E,F}\|_{\Sp}^p\le C_{d,\vec{\alpha},\beta}\Bound_{E,F}(p^{-1}).
\end{equation}
Moreover, if $0<\eps<1/2$ and $\log(1/\eps)\le\beta\mathcal{L}_E\mathcal{L}_F$, then
\[
 M_\eps(E,F)\le C_{d,\vec\alpha,\beta}\,
 \Bound_{E,F}\big(\log(1/\eps)\big).
\]
\end{theorem}

To deduce the plunge-count estimate from~\eqref{eq:mainSp}, we use Lemma~\ref{lem:spectral}, which gives
\begin{equation}\label{eqn:schatten_plunge}
 M_\eps(E,F)\le 2\|A_{E,F}\|_{\Sp}^{p}, \quad \mbox{where } p=(\log(1/\eps))^{-1}, \; 0 < \eps < 1/2.
\end{equation}

To obtain the bound on $M_\eps(cE,F)$, observe that if $E$ has geometric parameters $(\mathcal{L}_E,\mathcal{P}_E,\alpha_E)$, then $cE$ has geometric parameters $(c\mathcal{L}_E,c^{d-\alpha_E}\mathcal{P}_E,\alpha_E)$.
Thus, if $c\ge1$ and $\log(1/\eps)\le\widetilde\beta c$ for some $\widetilde\beta\ge1$, Theorem~\ref{thm:fractional} gives
\[
 M_\eps(cE,F)\lesssim c^{d-\alpha_*}[\log(1/\eps)]^{\alpha_*}
 \begin{cases}
  1+\log_+\dfrac{c}{\log(1/\eps)},&\alpha_E=\alpha_F,\\[4pt]
  1,&\alpha_E\ne\alpha_F.
 \end{cases}
\]
Here, the implicit constants depend only on the fixed geometric data of $E,F$ and on $\widetilde\beta$.
The smaller of $\alpha_E$ and $\alpha_F$ determines the powers of $c$ and $\log(1/\eps)$ in this bound.
The additional logarithmic factor appears only when $\alpha_E=\alpha_F$.

If $E$ and $F$ are Minkowski-admissible, with $\alpha_E=\alpha_F=1$, then our theorem shows that
\begin{equation}\label{eq:codimone2}
M_\eps(cE,F)
\lesssim c^{d-1}\log(1/\eps)
\left[1+\log_+\frac{c}{\log(1/\eps)}\right], \qquad \mbox{ if } \log(1/\eps) \leq \widetilde{\beta} c.
\end{equation}

\subsection{Stability under perturbations}
We next consider perturbations of both the spatial and frequency sets.
Starting from fixed reference sets, we allow arbitrary bounded measurable perturbations, without imposing boundary regularity on the perturbed sets.
Their contribution is controlled by the grid counts of the corresponding symmetric differences.

Let $H\subset\R^d$ be a measurable set.
For each $a>0$, fix a grid of half-open cubes of sidelength $a$, and let $\cN_a(H)$ denote the number of cubes $Q$ in this grid satisfying $|Q\cap H|>0$.
For bounded $H$, this number is finite.
Translating the grid changes $\cN_a(H)$ by at most a multiplicative constant depending only on $d$.

\begin{theorem}[Stability under perturbations]\label{thm:stability}
Let $d\ge2$, and let $E_0,F_0,E,F\subset\R^d$ be bounded measurable sets with $|E_0|,|F_0|>0$.
Suppose $E_0\cup E\subset Q_{E_0}$ and $F_0\subset Q_{F_0}$, where $Q_{E_0},Q_{F_0}$ are axis-parallel cubes of sidelengths $\mathcal{L}_{E_0},\mathcal{L}_{F_0}>0$.

For $0<p\le1$, put $\tau=p^{-1}$.
Then
\begin{equation}\label{eq:stability}
 \|A_{E,F}\|_{\Sp}^p\le C_d\Big[\|A_{E_0,F_0}\|_{\Sp}^p+\tau^d\cN_{\tau/\mathcal{L}_{F_0}}(E\triangle E_0)+\tau^d\cN_{\tau/\mathcal{L}_{E_0}}(F\triangle F_0)\Big].
\end{equation}
The same right-hand side bounds $M_\eps(E,F)$ when $0<\eps<1/2$, $\tau=\log(1/\eps)$ and $p=1/\tau$.
\end{theorem}

When $E_0$ and $F_0$ satisfy the hypotheses of Theorem~\ref{thm:fractional}, we can use~\eqref{eq:mainSp} to estimate the first term on the right-hand side of~\eqref{eq:stability} in the indicated range of $p$.
We give a sample application of this perturbation theorem in Section~\ref{sec:pert}.

\subsection{Relation to earlier work}
Quantitative bounds on the plunge count for higher-dimensional domains appear in~\cite{Gioev2006,ArieAzita23,HIM-II,MarcecaRomeroSpeckbacher,HIM-trace-rough,Kulikov-Larsen}.

Kulikov and Dam Larsen~\cite{Kulikov-Larsen} obtained uniform bounds on $M_\eps(cE,F)$ for Minkowski-admissible domains.
Their general estimate contains a squared logarithmic factor, equivalent up to constants in the relevant regime to
\[
 \left[1+\log_+\frac{c}{\log(1/\eps)}\right]^2.
\]
They obtain a single logarithmic factor when one of the domains is a finite union of parallelepipeds with disjoint interiors.
Our estimate~\eqref{eq:codimone2} removes the additional logarithmic factor in the general case, and Theorem~\ref{thm:fractional} extends the analysis to fractional boundary codimensions.
For each fixed $0<\eps<1/2$, the growth rate $c^{d-1}\log c$ is optimal over the class of Minkowski-admissible domains in every dimension, as follows from the asymptotic formulas of Landau and Widom in dimension one and Sobolev in higher dimensions~\cite{LandauWidom80,Sobolev2015}.


\subsection{Applications}

In broadband beamforming, a band-limited plane wave reaches the sensors of an array at different times.
A snapshot of the array thus samples a single waveform over an interval whose length is the spread in arrival times.
When the time-bandwidth product is small compared with the number of sensors, the leading Slepian modes provide a low-dimensional representation of the snapshot, allowing its accurate recovery from relatively few linear measurements~\cite{DeLude2022}.
Related estimates describe the spatial degrees of freedom of antenna arrays~\cite{Poon2005}.
Other applications include compressive sensing~\cite{Davenport2012}, multitaper spectral estimation~\cite{abreu2017mse,thomson1982}, and quadrature for band-limited functions~\cite{osipov2014evaluation}.

In mathematical physics, the eigenvalues in the transition region play a central role in estimates for the entanglement entropy of free fermion systems~\cite{Gioev2006,GioevKlich2006,Kulikov-Larsen}.

\subsection{Discussion of methods and outline of proof}
Our proof builds on the dyadic decomposition and Schatten quasi-norm estimates of Marceca, Romero and Speckbacher~\cite{MarcecaRomeroSpeckbacher} and the Whitney separation argument of Kulikov and Dam Larsen~\cite{Kulikov-Larsen}.
By~\eqref{eqn:schatten_plunge}, it suffices to bound $\|A_{E,F}\|_{\Sp}^p$ for $p=(\log(1/\eps))^{-1}$.
We decompose $E$ into Whitney cubes above a cutoff scale and a remaining boundary layer, and use Schatten subadditivity to sum the contributions.
As in~\cite{Kulikov-Larsen}, the boundary layer is covered by cubes of a common sidelength and estimated using local Fourier bounds.
For the larger Whitney cubes $Q$, the containment $2Q\subset E$ allows us to use the separation between $Q$ and $E^c$.

To exploit this separation for a general frequency domain, we smooth $\one_F$ by convolution with a band-limited kernel whose order depends on $p$.
The smoothed multiplier has an inverse Fourier transform supported sufficiently close to the origin that its contribution between $Q$ and $(2Q)^c$ vanishes.
We estimate the remaining multiplier using the boundary-neighborhood bounds for $F$ and the local Fourier estimate on cubes.
Combining this estimate with the Whitney cube count for $E$ yields a sum over dyadic scales $r$ with weight $r^{\alpha_E-\alpha_F}$.
When $\alpha_E=\alpha_F$, the bound is independent of the scale, and summing over the scales produces a single logarithmic factor.
Otherwise, the sum is controlled by one endpoint scale.

Finally, the stability estimate follows by expressing the difference between the perturbed and reference operators in terms supported on the symmetric differences of the domains, and applying the local Fourier estimate and Schatten subadditivity.

\subsection{Notation and constants}
Throughout, $C$ denotes an absolute constant (independent of all parameters), while $C_X$ denotes a positive constant depending on parameters $X$.
We write $A\lesssim_X B$ if $A\le C_XB$, and $A\asymp_X B$ if both $A\lesssim_X B$ and $B\lesssim_X A$.

\section{Preliminaries}
For $0<p\le1$, $X,Y\in\Sp$, and bounded operators $U,V$, we shall use the ideal property and Schatten subadditivity (see~\cite[Theorem~11.5.9]{BirmanSolomjak87})
\begin{equation}\label{eq:ideal}
 \|UXV\|_{\Sp}\le\|U\|\,\|X\|_{\Sp}\,\|V\|,\qquad
 \|X+Y\|_{\Sp}^p\le\|X\|_{\Sp}^p+\|Y\|_{\Sp}^p.
\end{equation}

Recall that $A_{E,F}=(I-P_E)\BB_FP_E$, where $\BB_F=\mathcal F^{-1}P_F\mathcal F$.
\begin{lemma}[Schatten-to-plunge count estimate]\label{lem:spectral}
Let $E,F\subset\R^d$ be bounded measurable sets.
For $0<p\le1$ and $0<\eps<1/2$, we have
\begin{equation}\label{eq:spectralcount}
 M_\eps(E,F)\le[\eps(1-\eps)]^{-p/2}\|A_{E,F}\|_{\Sp}^p.
\end{equation}
Furthermore, if $p=1/\log(1/\eps)$ then
\begin{equation}\label{eq:spectralcount2}
M_\eps(E,F)
\le 2\|A_{E,F}\|_{\Sp}^p.
\end{equation}
\end{lemma}
\begin{proof}
Since $\BB_F$ is an orthogonal projection, $A_{E,F}^* A_{E,F} = P_E \BB_F (I-P_E) \BB_F P_E=T_{E,F}-T_{E,F}^2$.
The nonzero singular values of $A_{E,F}$ are the nonzero numbers $\sqrt{\lambda_j(1-\lambda_j)}$, counted with multiplicity.
Each plunge eigenvalue produces a singular value exceeding $\sqrt{\eps(1-\eps)}$, and summing the $p$th powers gives \eqref{eq:spectralcount}.
Finally, if $p=1/\log(1/\eps)$ then $(\eps(1-\eps))^{-p/2} \le \eps^{-p} = 2$, giving \eqref{eq:spectralcount2}.
\end{proof}

\begin{lemma}\label{lem:globaltube}
Let $G\subset\R^d$ be a bounded measurable set of positive measure with geometric parameters $(\mathcal{L}_G,\mathcal{P}_G,\alpha_G)$ as in~\eqref{eq:quantitative}.
Then
\begin{equation}\label{eq:lowercontent}
 \mathcal{P}_G\ge c_d \mathcal{L}_G^{d-\alpha_G},
\end{equation}
and, for every $t>0$,
\begin{equation}\label{eq:globaltube}
 |(\partial G)_t|\le C_d\mathcal{P}_Gt^{\alpha_G}(1+t/\mathcal{L}_G)^{d-\alpha_G}.
\end{equation}
\end{lemma}
\begin{proof}
A ball of radius $\mathcal{L}_G$ centered at any boundary point of $G$ lies in $(\partial G)_{\mathcal{L}_G}$, so \eqref{eq:quantitative} gives \eqref{eq:lowercontent}.
For $t\le \mathcal{L}_G$, use \eqref{eq:quantitative}.
For $t>\mathcal{L}_G$, the containing cube gives $|(\partial G)_t|\le C_dt^d$.
Combining this with \eqref{eq:lowercontent} proves \eqref{eq:globaltube}.
\end{proof}

The next estimate follows by tensorization from the exponential decay of the singular values of the one-dimensional truncated Fourier transform beyond the time-bandwidth scale.
See, for example, \cite[Lemma~1.8]{Kulikov-Larsen} and \cite{bonamiKaroui2020random,osipov2013bounds}.
For completeness, we give a short proof using Taylor approximation.

\begin{lemma}[Local Fourier estimate on cubes]\label{lem:rect}
If $Q_0,Q_1\subset\R^d$ are axis-parallel cubes of sidelengths $r_0,r_1>0$ and $0<p\le1$, then
\begin{equation}\label{eq:rect}
 \|P_{Q_1}\F P_{Q_0}\|_{\Sp}^{p}\le C_d(r_0 r_1 +p^{-1})^d.
\end{equation}
\end{lemma}
\begin{proof}
Since the Schatten quasi-norm is multiplicative under tensor products, it suffices to prove the estimate for $d=1$.

Let $I_0,I_1\subset\R$ be intervals of lengths $r_0$ and $r_1$, respectively, and let $\F_1$ be the one-dimensional unitary Fourier transform.
Write $s_j=s_j(P_{I_1}\F_1P_{I_0})$.
Translating the intervals introduces only unimodular phase factors and hence preserves the singular values.
After scaling both intervals to $I=(-\tfrac12,\tfrac12)$, the integral kernel of $P_{I_1}\F_1P_{I_0}$ is, up to unitary factors,
\[
 K(u,v)=(2\pi)^{-1/2}\sqrt w\,e^{-iwuv},
 \qquad w=r_0r_1,\quad u,v\in I.
\]
For an integer $n\ge1$, expanding $e^{-it}$ through degree $n-1$ in the variable $t=wuv$, we obtain
\[
 K(u,v)=K^{(n)}(u,v)+R_n(u,v),
 \qquad
 K^{(n)}(u,v)=(2\pi)^{-1/2}\sqrt w
 \sum_{j=0}^{n-1}\frac{(-iwuv)^j}{j!}.
\]
By the integral form of the Taylor remainder,
\[
 |R_n(u,v)|\le\sqrt w\,\frac{|wuv|^n}{n!}
 \le\sqrt w\,\frac{(w/4)^n}{n!}.
\]
The integral operator associated to $K^{(n)}$ has rank $n$.
By the variational characterization of singular values, $s_{n+1}$ is bounded by the operator norm of the remainder, and hence by its Hilbert--Schmidt norm.
Thus, using $n!\ge(n/e)^n$, we obtain
\[
 s_{n+1}\le
 \left(\int_I\int_I |R_n(u,v)|^2\,du\,dv\right)^{1/2}
 \le\sqrt w\,\frac{(w/4)^n}{n!}
 \le\sqrt w\left(\frac{ew}{4n}\right)^n.
\]
Therefore,
\[
 s_{n+1}\le\sqrt n\,4^{-n}\le 2^{-n}
 \qquad\text{if } n\ge ew.
\]
Furthermore, all singular values are bounded by $1$, since $P_{I_1}\F_1P_{I_0}$ is a compression of a unitary operator.
Consequently,
\[
 \|P_{I_1}\F_1P_{I_0}\|_{\Sp}^p
 \le\lceil ew\rceil+\sum_{n\ge\lceil ew\rceil}2^{-np}
 \le C(w+p^{-1}).
\]
This completes the proof.
\end{proof}

\section{Smoothing the frequency domain}

Throughout this section and the next, all cubes are axis-parallel, and $2Q$ denotes the cube concentric with $Q$ having twice its sidelength.

Our goal in this section is to estimate the interaction between a cube $Q$ and the complement of its concentric double $2Q$ under the frequency projection $\BB_F$.
We replace $\one_F$ by a smoothed multiplier whose convolution kernel has sufficiently small support that this interaction vanishes.
The remaining term is estimated using the geometry of $\partial F$.

\begin{lemma}[A band-limited smoothing kernel]\label{lem:sinc}
For any even integer $m\ge4$ and $\delta>0$, there exists a nonnegative function $\Phi=\Phi_{m,\delta}\in L^1(\R^d)\cap L^2(\R^d)$ satisfying $\int_{\R^d}\Phi(x)\,dx=1$,
\begin{equation}\label{eq:phisupp}
\supp \left(\F^{-1} \Phi \right) \subset [-\delta,\delta]^d, \quad \text{and}
\end{equation}
\begin{equation}\label{eq:phitail}
\int_{|z| \geq t} \Phi(z)\,dz \leq C_d \left(\frac{m}{\delta t} \right)^m \quad\text{for } t > 0.
\end{equation}
\end{lemma}
\begin{proof}
Set $a=\delta/(m+2)$ and define
\[
c_m^{-1}=\int_{\R}\left(\frac{\sin v}{v}\right)^{m+2}\,dv,
\qquad
\phi(z)=ac_m\left(\frac{\sin(az)}{az}\right)^{m+2},
\qquad
\Phi(z)=\prod_{j=1}^d\phi(z_j).
\]
Since $m$ is even, $\Phi\ge0$, and the choice of $c_m$ ensures that $\int_{\R^d}\Phi=1$.
The convolution theorem gives $\supp(\F^{-1}\Phi)\subset[-(m+2)a,(m+2)a]^d=[-\delta,\delta]^d$.

On $|v|\le(m+2)^{-1/2}$, the integrand defining $c_m^{-1}$ is bounded below by a positive absolute constant, so $c_m\le C\sqrt{m+2}$.
Consequently, for every $t>0$,
\[
\begin{aligned}
\int_{|z|\ge t}\phi(z)\,dz
&\le \frac{2c_m}{m+1}(at)^{-m-1}\\
&\le C\left(\frac{m}{\delta t}\right)^{m+1},
\end{aligned}
\]
where we used $(1+2/m)^{m+1}\le C$.
Combining this with the trivial bound by $1$ gives
\[
\int_{|z|\ge t}\phi(z)\,dz
\le C\left(\frac{m}{\delta t}\right)^m.
\]
Finally, $|z|\ge t$ implies $|z_j|\ge t$ for some $j$, so the product structure yields \eqref{eq:phitail}.
\end{proof}

\begin{lemma}[Weighted frequency-cube sum]\label{lem:weighted}
Let $F$ have geometric parameters $(\mathcal{L}_F,\mathcal{P}_F,\alpha_F)$ as in~\eqref{eq:quantitative}.
Let $0<p\le1$, $\delta>0$, and set
\begin{equation}\label{eq:params}
m=2\left\lceil\frac{d+2}{2p}\right\rceil,
\qquad
\ell=\frac{m}{\delta}.
\end{equation}
Suppose that $\ell\le\gamma\mathcal{L}_F$ for some $\gamma\ge1$.
Set $\Phi=\Phi_{m,\delta}$, $g=\one_F*\Phi$, and $h=\one_F-g$.
Partition $\R^d$ into a grid of cubes $J$ of sidelength $\ell$ and define $m_J=\operatorname*{ess\,sup}_{\xi\in J}|h(\xi)|$.
Then
\begin{equation}\label{eq:weighted}
\sum_Jm_J^p\le C_{d,\gamma}\mathcal{P}_F\ell^{\alpha_F-d}.
\end{equation}
\end{lemma}
\begin{proof}
Since $\Phi$ is nonnegative and normalized, $|h|\le1$.
Moreover,
\[
h(\xi)=\int_{\R^d}
\bigl(\one_F(\xi)-\one_F(\xi-z)\bigr)\Phi(z)\,dz.
\]
The integrand vanishes when $|z|<\dist(\xi,\partial F)$, so
\begin{equation}\label{eq:residual}
|h(\xi)|
\le\int_{|z|\ge\dist(\xi,\partial F)}
\Phi(z)\,dz.
\end{equation}

For $k\ge0$, let $\mathscr J_k$ consist of the grid cubes satisfying $k\ell\le\dist(J,\partial F)<(k+1)\ell$.
Each such cube lies in $(\partial F)_{(k+2)\ell}$.
Hence, by \eqref{eq:globaltube} and the assumption $\ell\le\gamma\mathcal L_F$,
\[
\begin{aligned}
\#\mathscr J_k
&\le \ell^{-d}|(\partial F)_{(k+2)\ell}|\\
&\le C_{d,\gamma}\mathcal P_F\ell^{\alpha_F-d}(k+3)^d.
\end{aligned}
\]
For $J\in\mathscr J_0$, use $m_J\le1$.
For $J\in\mathscr J_k$ with $k\ge1$, Lemma~\ref{lem:sinc} and \eqref{eq:residual} give
\[
m_J\le \int_{|z| \geq k \ell} \Phi(z)\,dz \le C_d\left(\frac{m}{\delta k\ell}\right)^m
=C_dk^{-m}.
\]
Since $mp \ge d+2$, we obtain
\[
\sum_Jm_J^p
\le C_{d,\gamma} \mathcal P_F\ell^{\alpha_F-d}
\left[1+\sum_{k\ge1}(k+3)^d k^{-mp}\right]
\le C_{d,\gamma} \mathcal P_F\ell^{\alpha_F-d}.
\]
This completes the proof.
\end{proof}

\begin{proposition}[Off-diagonal Schatten estimate]\label{prop:separated}
Let $F$ have geometric parameters $(\mathcal{L}_F,\mathcal{P}_F,\alpha_F)$ as in~\eqref{eq:quantitative}, and let $0<p\le1$.
If $Q\subset\R^d$ is a cube of sidelength $r\ge p^{-1}/\mathcal{L}_F$, then
\begin{equation}\label{eq:separated}
 \|P_{(2Q)^c}\BB_FP_Q\|_{\Sp}^p
 \le C_d\mathcal{P}_F\,r^{d-\alpha_F}p^{-\alpha_F}.
\end{equation}
\end{proposition}
\begin{proof}
Set $\delta=r/4$, and define $m,\ell,\Phi,g,h$ as in Lemma~\ref{lem:weighted}.
Since $m\asymp_d p^{-1}$ and $r\ge p^{-1}/\mathcal L_F$, we have
\[
\ell=\frac{4m}{r}\asymp_d\frac{1}{pr}\lesssim_d\mathcal L_F.
\]
By \eqref{eq:phisupp}, the convolution kernel of $\F^{-1}g\F$, given by $(\F^{-1}\one_F)(\F^{-1}\Phi)$, is supported in $[-\delta,\delta]^d$.
Since $Q+[-\delta,\delta]^d\subset 2Q$, we have
\[
P_{(2Q)^c}\F^{-1}g\F P_Q=0.
\]
Consequently, the ideal property and the Schatten $p$-triangle inequality give
\[
\|P_{(2Q)^c}\BB_FP_Q\|_{\Sp}^p
\le \|h\F P_Q\|_{\Sp}^p
\le \sum_J m_J^p\|P_J\F P_Q\|_{\Sp}^p,
\]
where $J$ ranges over frequency cubes of sidelength $\ell$.

Since $r\ell=4m\asymp_d p^{-1}$, Lemmas~\ref{lem:weighted} and~\ref{lem:rect} give
\[
\begin{aligned}
\|P_{(2Q)^c}\BB_FP_Q\|_{\Sp}^p
&\le C_d(r\ell+p^{-1})^d\mathcal P_F\ell^{\alpha_F-d}\\
&\le C_d\mathcal P_F r^{d-\alpha_F}p^{-\alpha_F}.
\end{aligned}
\]
This completes the proof.
\end{proof}

\section{The Whitney decomposition and proof of Theorem~\ref{thm:fractional}}

Throughout this section, we suppose that $E$ and $F$ have geometric parameters $(\mathcal{L}_E,\mathcal{P}_E,\alpha_E)$ and $(\mathcal{L}_F,\mathcal{P}_F,\alpha_F)$, respectively, as in~\eqref{eq:quantitative}.
We write $\ell(Q)$ for the sidelength of a cube $Q$.

\begin{lemma}[Whitney decomposition]\label{lem:whitney}
Put $U=\operatorname{int}E$.
There exists a Whitney decomposition $\cW$ of $U$ into dyadic cubes satisfying $2Q\subset U$ and
\begin{equation}\label{eq:whcount}
\#\{Q\in\cW:\ell(Q)=r\}
\le C_d\mathcal P_Er^{\alpha_E-d},
\qquad r>0.
\end{equation}
\end{lemma}
\begin{proof}
Choose maximal dyadic cubes whose concentric doubles lie in $U$.
These cubes cover $U$ and have pairwise disjoint interiors.
The parent of each maximal cube fails the doubled containment.
Hence every point of $Q$ lies within distance $C_d\ell(Q)$ of $\partial U\subset\partial E$.
Since $2Q\subset U\subset E$ for every $Q\in\cW$, we have $2\ell(Q)\le\mathcal L_E$.
Thus the left-hand side of~\eqref{eq:whcount} vanishes for $r>\mathcal L_E/2$.
For $0<r\le\mathcal L_E/2$, the disjointness of the cube interiors and \eqref{eq:globaltube} in Lemma~\ref{lem:globaltube} give
\[
\begin{aligned}
\#\{Q\in\cW:\ell(Q)=r\}\,r^d
&\le |(\partial E)_{C_dr}|\\
&\le C_d\mathcal P_Er^{\alpha_E}.
\end{aligned}
\]
This proves \eqref{eq:whcount}.
\end{proof}

\begin{proof}[Proof of Theorem~\ref{thm:fractional}]
Fix $p$ satisfying
\[
\frac{1}{\beta\mathcal L_E\mathcal L_F}\le p\le1,
\]
and put $\tau=p^{-1}$, $U=\operatorname{int}E$, and $\rho=\tau/\mathcal L_F$.
Thus $\rho\le\beta\mathcal L_E$.
The scale $\rho$ is the smallest sidelength for which Proposition~\ref{prop:separated} applies.
We estimate the contribution of the smaller Whitney cubes collectively using Lemma~\ref{lem:rect}.
Let
\[
E_\rho^{\mathrm{bd}}=\bigcup\{Q\in\cW:\ell(Q)<\rho\}.
\]
Since $|\partial E|=0$, the Whitney decomposition gives
\begin{equation}\label{eq:assembly}
A_{E,F}=P_{U^c}\BB_FP_{E_\rho^{\mathrm{bd}}}
+\sum_{\substack{Q\in\cW\\\ell(Q)\ge\rho}}
P_{U^c}\BB_FP_Q.
\end{equation}

To estimate the first term, partition $\R^d$ into grid cubes $G$ of side $\rho$ and retain those meeting $E_\rho^{\mathrm{bd}}$ in positive measure.
Every retained cube lies in $(\partial E)_{C_d\rho}$.
Since $\rho\le\beta\mathcal L_E$, \eqref{eq:globaltube} bounds their number by
\[
C_{d,\beta}\mathcal P_E\rho^{\alpha_E-d}.
\]
For each retained cube, Lemma~\ref{lem:rect} and the ideal property give
\[
\|P_{U^c}\BB_FP_{G\cap E_\rho^{\mathrm{bd}}}\|_{\Sp}^p
\le\|P_{Q_F}\F P_G\|_{\Sp}^p
\le C_d(\rho\mathcal L_F+\tau)^d
\le C_d\tau^d,
\]
where $Q_F$ is an enclosing cube for $F$ of side $\mathcal L_F$.
Summing and using $\rho\mathcal L_F=\tau$ and \eqref{eq:lowercontent}, we obtain
\begin{equation}\label{eq:terminal}
\begin{aligned}
\|P_{U^c}\BB_FP_{E_\rho^{\mathrm{bd}}}\|_{\Sp}^p
&\le C_{d,\beta}\mathcal P_E\rho^{\alpha_E-d}\tau^d\\
&= C_{d,\beta}\mathcal P_E\mathcal L_F^{d-\alpha_F}
\tau^{\alpha_F}\rho^{\alpha_E-\alpha_F}\\
&\le C_{d,\beta}\mathcal P_E\mathcal P_F
\tau^{\alpha_F}\rho^{\alpha_E-\alpha_F}.
\end{aligned}
\end{equation}

For each Whitney cube in the second term of \eqref{eq:assembly}, we have $U^c\subset(2Q)^c$ and $\ell(Q)\ge\rho=\tau/\mathcal L_F$.
Hence, by the ideal property, Proposition~\ref{prop:separated} and \eqref{eq:whcount}, we obtain, at each dyadic scale $r\ge\rho$,
\begin{equation}\label{eq:scale}
\sum_{\substack{Q\in\cW\\\ell(Q)=r}}\|P_{U^c}\BB_FP_Q\|_{\Sp}^p
\le C_d\mathcal P_E\mathcal P_F
\tau^{\alpha_F}r^{\alpha_E-\alpha_F}.
\end{equation}
Combining \eqref{eq:assembly}--\eqref{eq:scale} and applying Schatten subadditivity, we obtain
\[
\|A_{E,F}\|_{\Sp}^p
\le C_{d,\beta}\mathcal P_E\mathcal P_F\tau^{\alpha_F}
\left[
\rho^{\alpha_E-\alpha_F}
+\sum_{\substack{r\text{ dyadic}\\
\rho\le r\le\mathcal L_E}}
r^{\alpha_E-\alpha_F}
\right].
\]
Since $\rho\le\beta\mathcal L_E$, the bracket is bounded by
\[
C_{\vec\alpha,\beta}
\begin{cases}
1+\log_+(\mathcal L_E/\rho),
&\alpha_E=\alpha_F,\\
\rho^{\alpha_E-\alpha_F},
&\alpha_E<\alpha_F,\\
\mathcal L_E^{\alpha_E-\alpha_F},
&\alpha_E>\alpha_F.
\end{cases}
\]
Substituting $\rho=\tau/\mathcal L_F$ and recalling the definition of $\Bound_{E,F}$ in~\eqref{eq:geometric-bound}, we obtain
\[
\|A_{E,F}\|_{\Sp}^p
\le C_{d,\vec\alpha,\beta}\Bound_{E,F}(\tau),
\]
proving \eqref{eq:mainSp}.
The plunge-count estimate now follows from~\eqref{eqn:schatten_plunge}.
\end{proof}

\section{Stability under perturbations}\label{sec:pert}
\begin{proof}[Proof of Theorem~\ref{thm:stability}]
Put $\tau=p^{-1}$, $H_E=E\triangle E_0$, and $H_F=F\triangle F_0$.
Write $\Delta=P_E-P_{E_0}$ and $\Gamma=P_F-P_{F_0}$.
We have $\Delta=P_{H_E}\Delta=\Delta P_{H_E}$ and $\Gamma=P_{H_F}\Gamma=\Gamma P_{H_F}$, with operator norms at most one.
Adding and subtracting the appropriate terms gives
\[
\begin{aligned}
 A_{E,F}-A_{E_0,F_0}
 ={}&(I-P_E)\F^{-1}\Gamma\F P_E\\
 &+(I-P_E)\BB_{F_0}\Delta-\Delta \BB_{F_0}P_{E_0}.
\end{aligned}
\]
The first term has Schatten $p$ quasi-norm bounded by $\|P_{H_F}\F P_E\|_{\Sp}$; each of the remaining terms is bounded by $\|P_{F_0}\F P_{H_E}\|_{\Sp}$, using adjoints where necessary.
Applying the ideal property and Schatten subadditivity gives
\begin{equation}\label{eq:compare}
 \|A_{E,F}\|_{\Sp}^p\le\|A_{E_0,F_0}\|_{\Sp}^p
 +2\|P_{F_0}\F P_{H_E}\|_{\Sp}^p
 +\|P_{H_F}\F P_E\|_{\Sp}^p.
\end{equation}

Partition $H_E$, up to a null set, among the grid cubes $Q$ of sidelength $\tau/\mathcal{L}_{F_0}$ for which $|Q\cap H_E|>0$.
Since $F_0\subset Q_{F_0}$, the ideal property and Lemma~\ref{lem:rect} give
\[
 \|P_{F_0}\F P_{H_E\cap Q}\|_{\Sp}^p
 \le\|P_{Q_{F_0}}\F P_Q\|_{\Sp}^p
 \le C_d\bigl(\mathcal{L}_{F_0}(\tau/\mathcal{L}_{F_0})+\tau\bigr)^d\le C_d\tau^d.
\]
Summing over these cubes yields
\[
 \|P_{F_0}\F P_{H_E}\|_{\Sp}^p
 \le C_d\tau^d\cN_{\tau/\mathcal{L}_{F_0}}(H_E).
\]
Likewise, partition $H_F$ among its grid cubes $J$ of sidelength $\tau/\mathcal{L}_{E_0}$.
Since $E\subset Q_{E_0}$, the same argument gives
\[
 \|P_{H_F}\F P_E\|_{\Sp}^p
 \le C_d\tau^d\cN_{\tau/\mathcal{L}_{E_0}}(H_F).
\]
Combining these estimates proves \eqref{eq:stability}.

Finally, taking $p=1/\log(1/\eps)$ and applying Lemma~\ref{lem:spectral} gives the plunge-count bound, since $[\eps(1-\eps)]^{-p/2}\le2$.
\end{proof}

We now give a sample application of the perturbation theorem. 

\begin{corollary}[Stability under boundary perturbations]\label{cor:bound_pert}
Suppose $E_0,F_0,E,F$ are as in Theorem~\ref{thm:stability}, and also that $E_0,F_0$ satisfy \eqref{eq:quantitative} with boundary constants $\mathcal{P}_{E_0},\mathcal{P}_{F_0}$ and exponents $\alpha_{E_0},\alpha_{F_0}\in(0,1]$, respectively, and that, up to null sets,
\begin{equation}\label{eq:tubes}
 E\triangle E_0\subset(\partial E_0)_\kappa,
 \qquad F\triangle F_0\subset(\partial F_0)_\eta,
\end{equation}
where $0\le\kappa\le \mathcal{L}_{E_0}$ and $0\le\eta\le \mathcal{L}_{F_0}$.
Fix $\beta\ge1$.
If $0<\eps<1/2$ and $\tau=\log(1/\eps)\le\beta\mathcal{L}_{E_0}\mathcal{L}_{F_0}$, then
\begin{equation}\label{eq:tubebound}
 M_\eps(E,F)\le C_{d,\alpha_{E_0},\alpha_{F_0},\beta}\Big[\Bound_{E_0,F_0}(\tau)+\mathcal{P}_{E_0}\mathcal{L}_{F_0}^d\kappa^{\alpha_{E_0}}+\mathcal{P}_{F_0}\mathcal{L}_{E_0}^d\eta^{\alpha_{F_0}}\Big].
\end{equation}
Here, $\Bound_{E_0,F_0}$ uses the quantitative data just specified.
\end{corollary}
\begin{proof}
Put
\[
p=\tau^{-1},\qquad
\delta_E=\frac{\tau}{\mathcal{L}_{F_0}},\qquad
\delta_F=\frac{\tau}{\mathcal{L}_{E_0}}.
\]
By the boundary-neighborhood condition \eqref{eq:quantitative} and Lemma~\ref{lem:globaltube}, the grid counts satisfy
\[
\begin{aligned}
 \tau^d\cN_{\delta_E}(E\triangle E_0)
 &\le C_{d,\beta}\mathcal{P}_{E_0}\mathcal{L}_{F_0}^d(\kappa+\delta_E)^{\alpha_{E_0}},\\
 \tau^d\cN_{\delta_F}(F\triangle F_0)
 &\le C_{d,\beta}\mathcal{P}_{F_0}\mathcal{L}_{E_0}^d(\eta+\delta_F)^{\alpha_{F_0}}.
\end{aligned}
\]
Since $(a+b)^\alpha\le a^\alpha+b^\alpha$ for $0<\alpha\le1$, and $\tau\le\beta \mathcal{L}_{E_0}\mathcal{L}_{F_0}$, it follows from \eqref{eq:lowercontent} that
\[
\begin{aligned}
\tau^d\bigl[\cN_{\delta_E}(E\triangle E_0)+\cN_{\delta_F}(F\triangle F_0)\bigr]\le C_{d,\beta}\bigl[
&\mathcal{P}_{E_0}\mathcal{L}_{F_0}^d\kappa^{\alpha_{E_0}}+\mathcal{P}_{F_0}\mathcal{L}_{E_0}^d\eta^{\alpha_{F_0}}\\
&+\Bound_{E_0,F_0}(\tau)\bigr].
\end{aligned}
\]
Finally, writing $\vec{\alpha}=(\alpha_{E_0},\alpha_{F_0})$ and applying Theorem~\ref{thm:fractional}, we obtain
\[
\|A_{E_0,F_0}\|_{\Sp}^p \leq C_{d,\vec{\alpha},\beta}\Bound_{E_0,F_0}(\tau).
\]
This completes the proof, thanks to Theorem~\ref{thm:stability}.
\end{proof}

\subsection*{AI declaration}
We used large language models -- specifically ChatGPT (Astra 6) and a customized model (HRT Axiom) trained by the first author -- in researching and writing this paper. These tools helped us generate initial proofs and generalize our main results (Theorems 1.1 and 1.2), and we also used ChatGPT for editorial revisions. That said, we independently checked every mathematical argument and take full responsibility for the final manuscript.

\printbibliography

@preamble{"\providecommand{\href}[2]{#2}"}

@article{osipov2013bounds,
  ids           = {Osipov13},
  author        = {Osipov, Andrei},
  title         = {Certain upper bounds on the eigenvalues associated with prolate spheroidal wave functions},
  journal       = {Appl. Comput. Harmon. Anal.},
  volume        = {35},
  number        = {2},
  pages         = {309--340},
  year          = {2013}
}

@article{bonamiKaroui2020random,
  author        = {Bonami, Aline and Karoui, Abderrazek},
  title         = {Random discretization of the finite {Fourier} transform and related kernel random matrices},
  journal       = {J. Fourier Anal. Appl.},
  volume        = {26},
  number        = {2},
  pages         = {29},
  year          = {2020},
  note          = {29 pp.}
}

@article{Gioev2006,
  author        = {Gioev, Dimitri},
  title         = {Szeg{\H{o}} limit theorem for operators with discontinuous symbols and applications to entanglement entropy},
  journal       = {Int. Math. Res. Not.},
  volume        = {2006},
  pages         = {O95181},
  year          = {2006}
}

@article{HIM-II,
  author        = {Hughes, Kevin and Israel, Arie and Mayeli, Azita},
  title         = {On the Eigenvalue Distribution of Spatio-Spectral Limiting Operators in Higher Dimensions, {II}},
  journal       = {J. Fourier Anal. Appl.},
  volume        = {31},
  number        = {4},
  pages         = {51},
  year          = {2025}
}

@misc{HIM-trace-rough,
  author        = {Hughes, Kevin and Israel, Arie and Mayeli, Azita},
  title         = {Trace bounds for limiting operators on rough domains},
  year          = {2026},
  howpublished  = {\href{https://arxiv.org/abs/2607.02996}{arXiv:2607.02996}}
}

@misc{Kulikov-Larsen,
  author        = {Kulikov, Aleksei and Dam Larsen, Martin},
  title         = {Sharp estimates for eigenvalues of localization operators with applications to area laws},
  year          = {2026},
  howpublished  = {\href{https://arxiv.org/abs/2603.23832}{arXiv:2603.23832}}
}

@article{MarcecaRomeroSpeckbacher,
  author        = {Marceca, Felipe and Romero, Jos{\'e} Luis and Speckbacher, Michael},
  title         = {Eigenvalue estimates for {Fourier} concentration operators on two domains},
  journal       = {Arch. Ration. Mech. Anal.},
  volume        = {248},
  pages         = {35},
  year          = {2024}
}

@article{abreu2017mse,
  author        = {Abreu, Lu{\'i}s Daniel and Romero, Jos{\'e} Luis},
  title         = {{MSE} Estimates for Multitaper Spectral Estimation and Off-Grid Compressive Sensing},
  journal       = {IEEE Trans. Inform. Theory},
  volume        = {63},
  number        = {12},
  pages         = {7770--7776},
  year          = {2017}
}

@article{Davenport2012,
  author        = {Davenport, Mark A. and Wakin, Michael B.},
  title         = {Compressive sensing of analog signals using discrete prolate spheroidal sequences},
  journal       = {Appl. Comput. Harmon. Anal.},
  volume        = {33},
  number        = {3},
  pages         = {438--472},
  year          = {2012}
}

@article{ArieAzita23,
  ids           = {israelmayeli2023acha},
  author        = {Israel, Arie and Mayeli, Azita},
  title         = {On the eigenvalue distribution of spatio-spectral limiting operators in higher dimensions},
  journal       = {Appl. Comput. Harmon. Anal.},
  volume        = {70},
  pages         = {101620},
  year          = {2024}
}

@article{Bell2,
  author        = {Landau, Henry J. and Pollak, Henry O.},
  title         = {Prolate spheroidal wave functions, {Fourier} analysis, and uncertainty -- II},
  journal       = {Bell System Tech. J.},
  volume        = {40},
  number        = {1},
  pages         = {65--84},
  year          = {1961}
}

@article{Bell3,
  author        = {Landau, Henry J. and Pollak, Henry O.},
  title         = {Prolate spheroidal wave functions, {Fourier} analysis, and uncertainty -- III : The dimension of the space of essentially time- and band-limited signals},
  journal       = {Bell System Tech. J.},
  volume        = {41},
  number        = {4},
  pages         = {1295--1336},
  year          = {1962}
}

@article{Landau75,
  author        = {Landau, Henry J.},
  title         = {On {Szeg{\"o}'s} eigenvalue distribution theorem and non-{Hermitian} kernels},
  journal       = {J. Anal. Math.},
  volume        = {28},
  number        = {1},
  pages         = {335--357},
  year          = {1975}
}

@article{LandauWidom80,
  author        = {Landau, Henry J. and Widom, Harold},
  title         = {Eigenvalue distribution of time and frequency limiting},
  journal       = {J. Math. Anal. Appl.},
  volume        = {77},
  number        = {2},
  pages         = {469--481},
  year          = {1980}
}

@article{osipov2014evaluation,
  author        = {Osipov, Andrei and Rokhlin, Vladimir},
  title         = {On the evaluation of prolate spheroidal wave functions and associated quadrature rules},
  journal       = {Appl. Comput. Harmon. Anal.},
  volume        = {36},
  number        = {1},
  pages         = {108--142},
  year          = {2014}
}

@article{Bell1,
  author        = {Slepian, David and Pollak, Henry O.},
  title         = {Prolate spheroidal wave functions, {Fourier} analysis, and uncertainty -- I},
  journal       = {Bell System Tech. J.},
  volume        = {40},
  number        = {1},
  pages         = {43--63},
  year          = {1961}
}

@article{Sobolev2015,
  ids           = {sobolev2014widom},
  author        = {Sobolev, Alexander V.},
  title         = {{Wiener--Hopf} operators in higher dimensions: The {Widom} conjecture for piece-wise smooth domains},
  journal       = {Integral Equations Operator Theory},
  volume        = {81},
  pages         = {435--449},
  year          = {2015}
}

@article{thomson1982,
  author        = {Thomson, David J.},
  title         = {Spectrum estimation and harmonic analysis},
  journal       = {Proc. IEEE},
  volume        = {70},
  number        = {9},
  pages         = {1055--1096},
  year          = {1982}
}

@misc{DeLude2022,
  author     = {DeLude, Coleman and Karnik, Santhosh and Davenport, Mark A. and Romberg, Justin},
  title      = {Broadband beamforming via linear embedding},
  year       = {2022},
  eprinttype = {arxiv},
  eprint     = {2206.07143}
}

@article{Poon2005,
  author = {Poon, Ada S. Y. and Brodersen, Robert W.
            and Tse, David N. C.},
  title = {Degrees of freedom in multiple-antenna
           channels: A signal space approach},
  journal = {IEEE Trans. Inform. Theory},
  volume = {51},
  number = {2},
  pages = {523--536},
  year = {2005},
  doi = {10.1109/TIT.2004.840892}
}

@article{GioevKlich2006,
  author       = {Gioev, Dimitri and Klich, Israel},
  title        = {Entanglement entropy of fermions in any dimension and the {Widom} conjecture},
  journaltitle = {Phys. Rev. Lett.},
  volume       = {96},
  eid          = {100503},
  year         = {2006},
  doi          = {10.1103/PhysRevLett.96.100503}
}

@inbook{FLSS2026,
  author     = {Fournais, S{\o}ren and Larsen, Martin Dam and Seiringer, Robert and Solovej, Jan Philip},
  title      = {The {Widom} conjecture with optimal regularity assumptions},
  bookauthor = {Larsen, Martin Dam},
  booktitle  = {Spectral estimates for {Wiener--Hopf} operators with applications to area laws},
  chapter    = {3},
  pages      = {23--96},
  note       = {PhD thesis, University of Copenhagen},
  year       = {2026},
  url        = {https://www.math.ku.dk/bibliotek/arkivet/phd-theses/2026/Martin_Dam_Larsen-phd_thesis.pdf}
}

@book{BirmanSolomjak87,
  author    = {Birman, Mikhail Sh. and Solomjak, Mikhail Z.},
  title     = {Spectral Theory of Self-Adjoint Operators in {Hilbert} Space},
  series    = {Mathematics and Its Applications (Soviet Series)},
  volume    = {5},
  publisher = {D. Reidel Publishing Company},
  location  = {Dordrecht},
  year      = {1987}
}

\end{document}